\documentclass[11pt]{amsart}
\usepackage{amsmath,amssymb,url,hyperref}
\usepackage[a4paper,left=3cm,top=3cm,bottom=3cm,right=3cm]{geometry}
\hypersetup{hidelinks,pdftitle={Polynomial concentration, product coefficients, and Mahler measure}}
\numberwithin{equation}{section}
\newtheorem{theorem}{Theorem}

\newtheorem{lemma}{Lemma}[section]

\newtheorem{corollary}[lemma]{Corollary}
\newcommand{\K}{\mathbb K}
\newcommand{\R}{\mathbb R}
\newcommand{\C}{\mathbb C}
\newcommand{\Z}{\mathbb Z}

\title[Concentration and polynomial products]{Polynomial concentration, product coefficients, and Mahler measure}
\author[G. Ara\'ujo]{Gustavo Ara\'ujo}
\address{Departamento de Matem\'atica, Universidade Estadual da Para\'iba, Campina Grande, PB, Brazil}
\email{gustavoaraujo@servidor.uepb.edu.br}
\author[A. Barbosa]{Anderson Barbosa}
\address{Departamento de Ci\^encias Exatas e Tecnologia da Informa\c{c}\~ao, Universidade Federal Rural do Semi-\'Arido, Angicos, RN, Brazil}
\email{anderson.barbosa@ufersa.edu.br}
\author[D. M. Pellegrino]{Daniel M. Pellegrino}
\address{Departamento de Matem\'atica, Universidade Federal da Para\'iba, Jo\~ao Pessoa, PB, Brazil}
\email{daniel.pellegrino@academico.ufpb.br}
\author[E. V. Teixeira]{Eduardo V. Teixeira}
\address{Department of Mathematics, Oklahoma State University, Stillwater, OK 74078, USA}
\email{eduardo.teixeira@okstate.edu}



\begin{document}

\begin{abstract}
For a polynomial $P$, let $|P|_1$ and $|P|_\infty$ denote the sum and the maximum of the moduli of its coefficients. We settle a problem of Beauzamy, Enflo and Wang (1992) by determining the best constant in $|PQ|_\infty\ge\gamma|P|_\infty|Q|_\infty$ when $|P|_\infty\ge |P|_1/2$ and $|Q(0)|\ge |Q|_1/2$. The constant is the same over the real and complex fields, namely $0.4949720660\ldots$. We determine all cases of equality for nonzero polynomials and find the order of the bounds in their more general product problem. We also obtain the sharp exponential rate in Beauzamy's generalized Jensen inequality and give a negative answer to a question of Varga and Pritsker (1996).
\end{abstract}

\maketitle

\section{Introduction}

Let $\K\in\{\R,\C\}$. For a polynomial $P(z)=\sum_{j\ge0}a_jz^j\in\K[z]$, write
\[
 |P|_p=\left(\sum_{j\ge0}|a_j|^p\right)^{1/p}\quad(0<p<\infty),\qquad
 |P|_\infty=\max_{j\ge0}|a_j|.
\]
Coefficients beyond the degree are zero. For $0<p<1$, $|\cdot|_p$ is a quasi-norm. The notation $|\cdot|_p$ refers to coefficients, and $\|\cdot\|_{L^p}$ to functions.

\smallskip
\noindent\textit{The largest coefficient of a product.}
In 1992 Beauzamy, Enflo and Wang posed the following problem \cite[Section~1.D, p.~7 of the June 1992 version]{BEW}. Let $P(z)=\sum_{j\ge0}a_jz^j$ and $Q(z)=\sum_{j\ge0}b_jz^j$ be polynomials in $\K[z]$. Suppose that, for some $n\ge0$, $a_n\ne0$ and $b_0\ne0$ satisfy
\[
|a_n|\geq\frac12|P|_1,
\qquad
|b_0|\geq\frac12|Q|_1.
\]
They asked for the largest constant $\gamma_{\K}$ for which
\[
|PQ|_\infty\geq \gamma_{\K}|P|_\infty|Q|_\infty
\]
holds for all such pairs.

Dividing $P$ by $a_n$ and $Q$ by $b_0$ gives the normalization
\begin{equation}\label{normal}
a_n=b_0=1, \qquad \sum_{j\neq n}|a_j|\leq1, \qquad \sum_{j\geq1}|b_j|\leq1.
\end{equation}
Both normalized polynomials have coefficient supremum one, so
\begin{equation}\label{gamma}
	\gamma_{\K}=\inf\big\{|PQ|_\infty:P,Q\in\K[z]\text{ satisfy \eqref{normal} for some }n\big\}.
\end{equation}

In 1988, Fabre \cite{Fabre} proved that, under the additional assumption $n=\deg P$, the optimal constant is $1/2$. Without this restriction, Beauzamy, Enflo and Wang \cite[Section 1.D]{BEW} observed that the optimal constant is strictly smaller than $1/2$ and offered a prize for its determination.

\begin{theorem}\label{main}
Let $\tau$ be the unique root in $(91/100,94/100)$ of
\begin{equation*}
 t^4+6t^3+5t^2-4t-6=0.
\end{equation*}
The constants in \eqref{gamma} satisfy $\gamma_{\R}=\gamma_{\C}=\gamma$, where
\begin{equation*}
 \gamma=\frac{\tau^3+\tau^2-2\tau+2}{\tau(\tau+3)}=0.4949720660\ldots.
\end{equation*}
Moreover, a pair $P,Q \in \K[z]$ satisfying \eqref{normal} attains the minimum $|PQ|_{\infty}=\gamma$ if and only if there exist integers $j\ge1$ and $n\ge2j$ and a scalar $\lambda\in\K$ with $|\lambda|=1$ such that
\begin{equation}\label{allpairs}
P(z)=\lambda^{-2}z^{n-2j}P_*(\lambda z^j),\qquad Q(z)=Q_*(\lambda z^j),
\end{equation}
where
\begin{equation*}
\begin{aligned}
P_*(z)&=\frac{(1-\tau)(\tau+2)+2z}{\tau(\tau+3)}+z^2+\frac{2(\tau^2+2\tau-2)}{\tau(\tau+3)}z^3,\\
Q_*(z)&=1-\tau z+(1-\tau)z^2.
\end{aligned}
\end{equation*}
\end{theorem}

\smallskip
\noindent\textit{The order of the product bounds.}
Beauzamy and Enflo also considered products in which the second factor has a prescribed concentration at low degrees. Fix $0<d,\eta\le1$ and an integer $k\ge0$. For nonzero $P,Q\in\K[z]$, with $Q(z)=\sum_{j\ge0}b_jz^j$, consider the conditions
\[
 |P|_\infty\ge d|P|_1,\qquad
 \left(\sum_{j=0}^k|b_j|^2\right)^{1/2}\ge\eta|Q|_2 .
\]
Let $\Lambda_k^{\K}(d,\eta)$ be the infimum, over all pairs satisfying these conditions, of
\[
 \frac{|PQ|_\infty}{|P|_2\,|Q|_2}.
\]
Beauzamy and Enflo \cite{BE} proved that this infimum is positive for every $d,\eta,k$, independently of the degrees of $P$ and $Q$. Their lower bound was of triple-exponential type in $k$. In their June 1992 account, Beauzamy, Enflo and Wang \cite[Section~1.C]{BEW} report that Enflo \cite{Enflo} reduced this to double-exponential decay and suggest that a single exponential should give the correct order. For further developments on estimates for norms of polynomial products, see \cite{A,BBEM}; in particular, \cite{A} extends some results of Beauzamy and Enflo. The answer depends on whether $d$ is less than, equal to, or greater than $1/2$.

In the statements below, $X_k\asymp_{d,\eta}Y_k$ means that there are positive constants $c,C$, depending only on $d,\eta$, such that $cY_k\le X_k\le CY_k$ for all sufficiently large $k$; analogous notation is used for other parameters. The comparison constants may be chosen uniformly over the two scalar fields.

\begin{theorem}\label{thm:concentration}
For $\K=\R$ or $\C$ and fixed $0<d,\eta\le1$, the orders as $k\to\infty$ are given by
\[
 \begin{aligned}
 \log\frac{1}{\Lambda_k^{\K}(d,\eta)}
    &\asymp_{d,\eta} k                 && (0<d<1/2),\\
 \Lambda_k^{\K}(d,\eta)
    &\asymp_{\eta} (k+1)^{-5/2}       && (d=1/2),\\
 \Lambda_k^{\K}(d,\eta)
    &\asymp_{d,\eta} (k+1)^{-1/2}     && (1/2<d\le1).
 \end{aligned}
\]
\end{theorem}

The pairs in Theorem~\ref{main} are admissible for $\Lambda_0^{\K}(1/2,1/\sqrt2)$, since $\sum_{j>0}|b_j|^2\le(\sum_{j>0}|b_j|)^2\le |b_0|^2$. Note that the coefficient norms in the two estimates are different.

To see the role of $d=1/2$, shift a coefficient of largest modulus in $P$ to the origin and divide by that coefficient. The resulting Laurent polynomial has the form $1+U$, with zero constant coefficient in $U$ and $|U|_1\le(1-d)/d$, where the coefficient norm is now taken over integer exponents. Above half concentration the reverse triangle inequality applies. At half concentration the example $P(z)=(1-z)^2$ acts on the coefficients of $Q$ by second differences; the matching lower bound follows from a convolution estimate. Below half concentration the first factor can approximate a function vanishing on an arc, on which the second factor concentrates. The next theorem gives estimates uniform in $d$ near $1/2$.

\begin{theorem}\label{thm:transition}
Fix $0<\eta\le1$ and $\K\in\{\R,\C\}$, and write $\Lambda_k=\Lambda_k^{\K}$. For $0<d\le1/2$ put $\epsilon=d^{-1}-2$. There exist absolute constants $\epsilon_0,c,C>0$ and a constant $c_\eta>0$ depending only on $\eta$ such that, for $0\le\epsilon\le\epsilon_0$ and $k\ge0$,
\[
 c_\eta(k+1)^{-5/2}e^{-Ck\sqrt\epsilon}
 \le\Lambda_k(d,\eta)\le
 C(k+1)^{-5/2}e^{-ck\sqrt\epsilon}.
\]
For $1/2\le d\le1$ and every integer $k\ge0$, with positive comparison constants depending only on $\eta$ (uniformly in $d$, $k$ and $\K$),
\[
 \Lambda_k(d,\eta)\asymp_\eta (k+1)^{-5/2}+(2d-1)(k+1)^{-1/2}.
\]
Thus the transition occurs when $|d-1/2|$ has order $(k+1)^{-2}$.
\end{theorem}

\smallskip
\noindent\textit{The generalized Jensen inequality.}
Write $\mathbb T=\{z\in\C:|z|=1\}$, $\mathbb D=\{z\in\C:|z|<1\}$ and $\mathbb N_0=\{0,1,2,\ldots\}$. We use normalized Haar measure $m$ on $\mathbb T$. The Mahler measure of a nonzero polynomial $P\in\C[z]$ is
\[
 M(P)=\exp\left(\int_{\mathbb T}\log|P|\,dm\right).
\]
For $0<p\le\infty$, $0<d\le1$, $k\in\mathbb N_0$ and a nonzero polynomial $P(z)=\sum_{j\ge0}a_jz^j\in\C[z]$, set
\[
 \delta_{k,p}(P)=\frac{|\sum_{j=0}^k a_jz^j|_p}{|P|_p},\qquad
 C_p(d,k)=\inf_{\substack{0\ne P\in\C[z]\\ \delta_{k,p}(P)\ge d}}\log\frac{M(P)}{|P|_p}.
\]
We abbreviate $\delta_{k,1}(P)$ to $\delta_k(P)$ and $C_1(d,k)$ to $C(d,k)$. All logarithms are natural.

Beauzamy's generalized Jensen inequality \cite{BJ86} asserts that $C(d,k)>-\infty$ for each $d>0$ and $k$. His estimates give $\liminf_{k\to\infty} C(d,k)/k\ge-2$ for fixed $0<d<1$ and $\limsup_{k\to\infty} C(1/2,k)/k\le-2\log 2$. In \cite{BJ90} he studied the related minimization problem with the boundary supremum norm $\|\cdot\|_{L^\infty(\mathbb T)}$ in the normalization and in the denominator of the concentration ratio, in the setting of $H^\infty$, and solved it for $k=1$. For $1<p\le2$, the estimates of Radenovi\'c and Pavlovi\'c \cite[pp.~76--78]{RP} give
\[
 \liminf_{k\to\infty}\frac{C_p(d,k)}{k}\ge-2
 \qquad (0<d<1)
\]
and
\[
 \limsup_{k\to\infty}\frac{C_p(d,k)}{k}\le-2\log 2
 \qquad (0<d\le2^{-1/p}).
\]
For $0<p<1$, Pavlovi\'c and Radenovi\'c \cite[Theorems~2 and~3]{PR02} proved the same asymptotic lower estimate for all $0<d<1$ and the upper estimate with coefficient $-2\log 2$ for $d\le2^{-1/p}$ (their concentration parameter is $d^p$ in our notation). See also Pavlovi\'c \cite{P08} for $p=2$. For $p>2$, Pavlovi\'c, Caki\'c, Rajovi\'c and Radenovi\'c \cite{PCRR09} studied a related functional with the boundary $L^p$ norm in place of the coefficient norm in both the normalization and the denominator of the concentration ratio. We show that the coefficient of $k$ in the lower estimate is optimal for all $0<p\le\infty$ and $0<d<1$.

\begin{theorem}\label{thm:jensen}
Fix $0<p\le\infty$. For every fixed $0<d<1$,
\[
 \lim_{k\to\infty}\frac{C_p(d,k)}k=-2.
\]
Real polynomials without zeros in the closed unit disk suffice for the upper bound.
\end{theorem}

The lower estimate follows from the Poisson kernel and Cauchy's inequality; for the reverse estimate we use powers of dilates of a singular inner function. Write $K(P)=M(P)/|P|_1$ for nonzero $P$. Rigler, Trimble and Varga \cite{RTV} determined the corresponding infimum for Hurwitz polynomials (real polynomials with all their zeros in the open left half-plane). Varga and Pritsker \cite[Section~6, p.~377]{VP} asked whether $K(H)/K(P)$ is bounded by $2$, where $H$ minimizes $K$ among Hurwitz polynomials with concentration at least $\delta_k(P)$ at degree $k$. They also noted that none of their counterexamples used $H(z)=(1+z)^m$. We show that for $H(z)=(1+z)^{2k+1}$ and $\delta_k(P)=1/2$ the ratio can grow exponentially in $k$ (Corollary~\ref{cor:hurwitz}).

In proving Theorem~\ref{main} we use a suitable linear combination of three coefficients of $PQ$. At $d=1/2$ a resolvent estimate gives the lower bound in Theorem~\ref{thm:concentration}. In Theorem~\ref{thm:transition} we use the same resolvent with an analytic multiplier.

\section{Proof of Theorem~\ref{main}}\label{sec:dual}
\subsection{The dual estimate}

Let $P,Q$ satisfy \eqref{normal}. Extend the coefficient norms to Laurent polynomials (finite sums of integer powers of $z$). After replacing $P$ by $z^{-n}P$, which preserves all coefficient norms, we have
\begin{equation}\label{shift}
\begin{gathered}
 P(z)=\sum_{\ell\in\Z}a_\ell z^\ell,\qquad a_0=1,\qquad\sum_{\ell\ne0}|a_\ell|\le1,\\
 Q(z)=\sum_{\ell\ge0}b_\ell z^\ell,\qquad b_0=1,\qquad\sum_{\ell>0}|b_\ell|\le1.
\end{gathered}
\end{equation}
All sequences have finite support, and $b_\ell=0$ for $\ell<0$. Write $c_\ell=\sum_{i\in\Z}a_i b_{\ell-i}$ for the coefficient of $z^\ell$ in $PQ$ and put
\begin{equation}\label{Bt}
 B=\max_{\ell\in\Z}|c_\ell|,\qquad t=\max_{\ell>0}|b_\ell|.
\end{equation}
If $t=0$, then $B\ge1$. If $t>0$, choose an integer $j>0$ for which $|b_j|=t$. It suffices to prove the lower bound over $\C$. A rotation of the variable and, if necessary, conjugation of the coefficients allow us to assume that
\begin{equation}\label{rotation}
 b_j=-t,\qquad b_{2j}=s=x+iy,\qquad y\ge0,\qquad |s|\le1-t.
\end{equation}
We shall use only $c_{-j},c_0,c_j$.

\begin{lemma}\label{basic}
If $t\le1/2$, then $B\ge1/2$. If $t\ge1/2$, then $B\ge(2-t)/3$.
\end{lemma}
\begin{proof}
Since $c_0=1+\sum_{\ell>0}a_{-\ell}b_\ell$, we have $B\ge1-t$. For $t\ge1/2$, put $u=|a_{-j}|$. Every $|b_\ell|$ with $\ell>0$ and $\ell\ne j$ is at most $1-t$. Thus
\begin{equation}\label{basicineq}
 B\ge1-tu-(1-t)(1-u)=t-(2t-1)u,\qquad B\ge u-t(1-u).
\end{equation}
The second inequality follows from the formula for $c_{-j}$, since only indices $\ell<-j$ contribute in addition to $a_{-j}$. Substitution of $u\le(B+t)/(1+t)$ into the first inequality in \eqref{basicineq} gives $3tB\ge t(2-t)$.
\end{proof}

Since $a_0=1$ and $\sum_{\ell\ne0}|a_\ell|\le1$, we use a linear combination in which the coefficient of $a_0$ dominates the other coefficients. Take $wc_{-j}+c_0-vc_j$ with $v\ge0$. The choice $w=t-v+vs$ makes the coefficients of $a_j$ and $a_{-j}$ both equal to $-v$. It remains to bound the other coefficients of $a_\ell$, $\ell\ne0$, by $v$ in modulus.

\begin{lemma}\label{dual}
For $v\ge0$, define
\begin{equation}\label{params}
 w=t-v+vs, \ \ H=-t^2+tv+(1-tv)s, \ \ W=\max\{|w|,v\}, \ \ R=1-t-|s|.
\end{equation}
If
\begin{equation}\label{conditions}
 W\le1,\qquad |H|+vR\le v,\qquad 1-t-(1-W)|s|\le v,
\end{equation}
then
\begin{equation}\label{dualbound}
 B\ge\frac{1-(1-t)v}{1+v+|w|}.
\end{equation}
\end{lemma}
\begin{proof}
The coefficient of $a_\ell$ in $wc_{-j}+c_0-vc_j$ is
\begin{equation}\label{dell}
 d_\ell=wb_{-j-\ell}+b_{-\ell}-vb_{j-\ell}.
\end{equation}
In particular,
\begin{equation}\label{speciald}
 d_0=1+vt,\qquad d_j=d_{-j}=-v,\qquad d_{-2j}=H-vb_{3j}.
\end{equation}
Since $|b_{3j}|\le R$, the second condition of \eqref{conditions} gives $|d_{-2j}|\le v$. For $\ell\notin\{0,j,-j,-2j\}$, none of the three terms in \eqref{dell} uses $b_0$ or $b_j$. If one of them uses $b_{2j}$, it is multiplied by $w$ or $-v$, never by $1$. The other terms involve distinct indices. Using $W\le1$, we obtain
\begin{equation}\label{otherd}
 |d_\ell|\le W|s|+R=1-t-(1-W)|s|\le v.
\end{equation}
It follows from \eqref{shift}, \eqref{speciald} and \eqref{otherd} that
\begin{equation}\label{dualcalc}
 (1+v+|w|)B\ge|wc_{-j}+c_0-vc_j|\ge1+vt-v\sum_{\ell\ne0}|a_\ell|\ge1-(1-t)v.
\end{equation}
\end{proof}

\subsection{The sharp dual bound}

Terminating decimals in this section denote exact rational numbers.

To see when equality can hold in the dual estimate, consider $Q=1-tz^j+(1-t)z^{2j}$ and $P=uz^{-2j}+Xz^{-j}+1+Yz^j$, with $u,X,Y$ nonnegative real numbers. With positive $w,v$, equality in \eqref{dualcalc} requires $c_{-j}=c_0=-c_j=B$. Together with $u+X+Y=1$, this gives
\[
 X-tu=B,\quad 1-tX+(1-t)u=B,\quad Y-t+(1-t)X=-B,\quad u+X+Y=1.
\]
Their solution, for $9/10\le t\le1$, is
\begin{equation}\label{uXY}
 u=\frac{(1-t)(t+2)}{t(t+3)},\qquad X=\frac{2}{t(t+3)},\qquad Y=\frac{2(t^2+2t-2)}{t(t+3)},
\end{equation}
and $B=f(t)$, where we define $f:[.515,1]\to\R$ by
\begin{equation}\label{f}
 f(t)=\frac{t^3+t^2-2t+2}{t(t+3)}.
\end{equation}
The derivative is
\[
 f'(t)=\frac{t^4+6t^3+5t^2-4t-6}{t^2(t+3)^2}.
\]
Its numerator is strictly increasing on $[.515,1]$ and changes sign between $.922$ and $.923$. Thus $f$ has its minimum at the root $\tau$ in Theorem~\ref{main}. Write $c=f(\tau)=\gamma$. The preceding bracket for $\tau$ gives
\[
 c\ge\frac{.922^3+.922^2-2(.923)+2}{.923(3.923)}>.49,
 \qquad c\le f(369/400)<.495.
\]
We use the value $c$ itself in the dual estimate.

For $.515\le t<1$, put $r=1-t$ and
\[
 K=c^{-1}-1,\quad L=1+r/c,\quad G(v)=K-Lv.
\]
For $0<v\le t$ and $0\le q\le r$, define
\begin{equation}\label{Epoly}
 E(t,v,q)=c^2\big[v^3(t+q)^2-t(t-v)^2-v(1-tv)q^2+t(1-tv)G(v)^2\big].
\end{equation}

\begin{lemma}\label{algebra}
If $.515\le t<1$, $0<v<1/2$, $0\le q\le r$ and $G(v)\le t-v+vq$, then $E(t,v,q)\ge0$. Equality requires $t=\tau$ and $q=r$, with $G(v)=t-v+vr$.
\end{lemma}
\begin{proof}
The hypothesis gives $q_0\le q\le r$, where
\[
 q_0=\frac{K-t}{v}-\frac r c>0,\qquad
 v\ge v_*(t):=\frac{c+(1-2c)/r}{1+c}>\frac13.
\]
Here $q_0>0$ follows from $v<1/2$ and $1-2c+cr>r/2$. The coefficient of $q^2$ in $E$ is $c^2v(v^2+tv-1)<0$. It suffices to consider $q=q_0$ and $q=r$.

At $q=q_0$ we have $G(v)=t-v+vq_0$. Substitution in \eqref{Epoly} gives
\[
 E(t,v,q_0)=c^2v\big[v^2(t+q_0)^2-(-t^2+tv+(1-tv)q_0)^2\big].
\]
The inequality $-t^2+tv+(1-tv)q_0<v(t+q_0)$ follows from
$q_0(1-v(1+t))\le .485(1-1.515/3)<.515^2\le t^2$.
For the other inequality, substitute $v=(K-t)/(r/c+q_0)$ in $v(2t+rq_0)\ge t^2-q_0$. After multiplication by $c(r/c+q_0)$, this becomes $J(q_0)\ge0$, where
\[
 J(u)=cu^2+(2r-c)u+t\big[r^2+(1-2c)(2-r)\big].
\]
If $r\ge c/2$, all terms are nonnegative for $u\ge0$, and the constant term is positive. If $.16\le r<c/2$, completing the square gives
\[
 J(u)\ge tr^2-\frac{(c-2r)^2}{4c}
 \ge \frac34(.16)^2-\frac{(.5-.32)^2}{4(.49)}>0.
\]
If $r<.16$, then $J'(u)\le2(1+c)r-c<0$ for $0\le u\le r$. In this case
\[
 J(q_0)\ge J(r)=t(t+3)(f(t)-c)\ge0,
\]
with equality only at $t=\tau$, $q_0=r$. This proves the assertion at the first endpoint.

For the second endpoint put $F(t,v)=E(t,v,1-t)$. For fixed $v\le1/2$, this is strictly concave in $t$ on $[.515,1]$. Indeed, differentiating twice gives
\begin{align*}
 -F_{tt}(t,v)={}&6c^2t-2v
 +\big[8c^2+4c+(6-12c-6c^2)t\big]v^2\\
 &+\big[12(t-(1+c)/2)^2-(1+c)^2\big]v^3\\
 \ge{}&.72-2v+\frac{19}{8}v^2-\frac94v^3\\
 \ge{}&.72-2v+\frac54v^2>0.
\end{align*}
For the first inequality, $6c^2t>3(.49)^2>.72$, and
\[
 8c^2+4c+(6-12c-6c^2)t
 \ge 8(.49)^2+4(.49)-\tfrac32>\tfrac{19}{8},
\]
since $6-12c-6c^2\ge-3/2$ and $t\le1$. Also $12(t-(1+c)/2)^2-(1+c)^2\ge-9/4$. For the second inequality use $v^3\le v^2/2$. The last quadratic is decreasing on $[0,1/2]$ and has value $.0325$ at $1/2$.

For fixed $v$, the admissible $t$ form an interval $[.515,T]$, since $v_*(t)$ is strictly increasing and tends to infinity as $t\uparrow1$. At $T$ we have $v=v_*(T)$, so $q_0=1-T$ and the first endpoint estimate applies. At the left endpoint $F(.515,v)>0$: to see this, replace $c$ by $c_0=.495$ in $F/c^2$. This can only decrease the expression, since $G(v)=(1-rv)/c-1-v$ is nonnegative at $t=.515$, $v\le1/2$, and decreases with $c$. Denote the resulting polynomial, after multiplication by $c_0^2$, by $F_0$. Expansion at $t=.515$ gives
\[
 F_0(.515,v)\ge -.010v^3+.660v^2-.506v+.0978
 \ge .655v^2-.506v+.0978>0.
\]
The last discriminant is $(.506)^2-4(.655)(.0978)=-.0002$. Concavity now gives $F(t,v)>0$ unless $t=T$ and $T=\tau$. The two endpoint estimates and concavity in $q$ give the lemma, including its equality assertion.
\end{proof}

\begin{lemma}\label{middle}
For $.515\le t<1$, we have $B\ge c$. Equality requires $t=\tau$ and $s=1-t$.
\end{lemma}
\begin{proof}
Put $q=|s|$. The right-hand side of \eqref{dualbound} is at least $c$ precisely when $|w|\le K-Lv$. Choose the largest $v\in[0,t]$ satisfying $|w|\le G(v)$. Put
\[
 g(v)=G(v)-|t-v+vs|.
\]
The function $g:[0,t]\to\R$ is continuous and strictly decreasing: for $v_2>v_1$,
\[
 g(v_2)-g(v_1)\le(-L+|1-s|)(v_2-v_1)\le-r(c^{-1}-1)(v_2-v_1)<0.
\]
Also $g(0)=K-t>0$. If $g(t)\ge0$, choose $v=t$; otherwise take the unique zero of $g$ in $(0,t)$. In either case $|w|\le G(v)$, which is equivalent to
\begin{equation}\label{targetdual}
 1-rv\ge c(1+v+|w|).
\end{equation}
Since $v\le t$ and $q\le r$, we have $|w|\le t-v+vq\le t$, hence $W\le1$.

If $v=t$, then $v>r$, so the last condition of \eqref{conditions} holds. Also $H=(1-t^2)s$ and
\[
 |H|\le q<t(t+q),
\]
where the last inequality follows from $t^2-rq\ge t^2-r^2>0$. Thus $|H|+vR<v$ because $1-R=t+q$. The third inequality in \eqref{conditions} is also strict. Lemma~\ref{dual} gives $B\ge c$. If equality holds, \eqref{dualcalc} forces $a_\ell=0$ for $\ell\notin\{0,j,-j\}$. Then $c_{-j}=a_{-j}$ and $c_0=1-ta_{-j}$, giving $1\le |c_0|+t|c_{-j}|\le(1+t)B$, which contradicts $c<1/2$. Thus $B>c$ in this case.

For $0<v<t$, we have $g(v)=0$. Write $z=q/r\in[0,1]$. The inequality $G(v)=|w|\le t-v+vq$ gives
\begin{equation*}
 v\ge\frac{K-t}{r/c+q}=\frac{1+(K-1)/r}{c^{-1}+z}\ge\frac{c}{1+cz}.
\end{equation*}
The last condition of \eqref{conditions} follows from the two inequalities
\begin{equation}\label{tailroot}
 v>\frac{r-q}{1-q},\qquad v>\frac{r(1-q)}{1+q-q^2}.
\end{equation}
Indeed, after clearing positive denominators, the first follows from
\[
 c(1-rz)-r(1-z)(1+cz)=c-r+r(1-2c)z+rcz^2>0,
\]
and the second follows from
\[
 c(1+q-q^2)-r(1-q)(1+cz)=c-r(1-q)>0.
\]
Here $r\le.485<c$. The inequalities in \eqref{tailroot} respectively imply $v>r-(1-v)q$ and $v>r-(1-t+v-vq)q\ge r-(1-|w|)q$. Hence $v>r-(1-W)q$.

It remains to show $|H|\le v(t+q)$. Put $A=t-v$ and $D=1-tv$. Writing $x=\operatorname{Re}s$, we have
\[
 |w|^2=A^2+2vAx+v^2q^2,\qquad |H|^2=t^2A^2-2tADx+D^2q^2.
\]
Consequently,
\begin{equation*}
 |H|^2+\frac{tD}{v}|w|^2=\frac{t}{v}A^2+Dq^2.
\end{equation*}
Using $|w|=G(v)$, the remaining condition is equivalent to $E(t,v,q)\ge0$, by \eqref{Epoly}.

If $v\ge1/2$, the triangle inequality gives
\[
 |H|\le t^2-tv+(1-tv)q<v(t+q),
\]
because
\[
 v(2t+(1+t)q)-(t^2+q)
 \ge r(t-q/2)>0.
\]
For $v<1/2$ the hypothesis of Lemma~\ref{algebra} holds, so $E(t,v,q)\ge0$. In either case Lemma~\ref{dual} gives $B\ge c$.

If $B=c$ and $|H|<v(t+q)$, the strict bounds for the other coefficients of $a_\ell$ again imply that $P$ has support in $\{-j,0,j\}$, which is impossible as above. Thus equality requires $v<1/2$ and $E(t,v,q)=0$. By Lemma~\ref{algebra}, $t=\tau$, $q=r$ and $|w|=G(v)=t-v+vr$. Equality in the triangle inequality for $w=t-v+vs$, with $t>v>0$, forces $s=r$.
\end{proof}

\subsection{Sharpness and equality}\label{sec:extremal-proof}

\begin{proof}[Proof of Theorem~\ref{main}]
\noindent\textit{The lower bound.}
By Lemma~\ref{basic}, $B\ge.495>\gamma$ for $0\le t\le.515$. For $.515\le t<1$ use Lemma~\ref{middle}. If $t=1$, then $s=0$; Lemma~\ref{dual} with $v=w=1/2$ gives $B\ge1/2$.

\medskip

\noindent\textit{Sharpness.}
Set $t=\tau$ in \eqref{uXY}. The numbers $u,X,Y$ are positive and sum to one. For $P_*(z)=u+Xz+z^2+Yz^3$ and $Q_*(z)=1-tz+(1-t)z^2$, direct multiplication gives
\begin{equation}\label{sharp}
\begin{aligned}
 P_*Q_*={}&u+f(t)z+f(t)z^2-f(t)z^3\\
 &+(1-t-tY)z^4+(1-t)Yz^5.
\end{aligned}
\end{equation}
For $.91\le t\le.94$, \eqref{uXY} gives $0<u<.08$ and $0<Y<.43$. Hence $|1-t-tY|\le\max\{1-t,tY\}<.405$ and $(1-t)Y<.039$. Since $f(\tau)>.49$, the largest coefficient modulus in \eqref{sharp} is precisely $f(\tau)$. Both polynomials satisfy \eqref{normal} and have real coefficients. This proves sharpness over $\R$ and $\C$.

\medskip

\noindent\textit{The equality cases.}
Return to the shifted, normalized pair \eqref{shift}, with the rotation \eqref{rotation} when $t>0$. Suppose that $B=\gamma$. By the lower bound and Lemma~\ref{middle}, $t=\tau$ and $s=r=1-t$. In the normalization \eqref{rotation} the entire nonconstant coefficient mass of $Q$ is accounted for by $b_j=-t$ and $b_{2j}=r$. In particular,
\[
 Q(z)=1-tz^j+rz^{2j}.
\]
Use $v=(t^2+t-1)/(1+t^2)$ and $w=t(1-v)$, both strictly positive. The identity $f(t)(1+v+w)=1-rv$ follows by substitution. The coefficients in \eqref{speciald} are now $d_0=1+vt$ and $d_j=d_{-j}=d_{-2j}=-v$. For all other indices, \eqref{otherd} gives $|d_\ell|\le Wr\le r<v$ (use $.922<t<.923$). Equality in \eqref{dualcalc} gives
\[
 \sum_{\ell\ne0}|a_\ell|=1,\qquad
 \sum_{\ell\ne0}(v-|d_\ell|)|a_\ell|=0.
\]
It follows that $a_\ell=0$ for $\ell\notin\{-2j,-j,0,j\}$. Write $a_{-2j}=u'$, $a_{-j}=X'$ and $a_j=Y'$. Equality in the reverse triangle inequality in \eqref{dualcalc} now reads
\[
 |1+vt-v(u'+X'+Y')|=1+vt-v,
 \qquad |u'|+|X'|+|Y'|=1.
\]
Since $1+vt>v>0$, equality forces $u',X',Y'$ to be nonnegative real numbers. Indeed, putting $S=u'+X'+Y'$, the inequalities
\[
 |1+vt-vS|\ge 1+vt-v|S|\ge 1+vt-v
\]
are equalities only if $S=1$, and $|S|=|u'|+|X'|+|Y'|$ then forces the claimed signs.

The dual combination $wc_{-j}+c_0-vc_j$ equals the positive number $1+vt-v=(w+1+v)\gamma$. Its real part can attain this value, with $|c_\ell|\le\gamma$, only if
\[
 c_{-j}=c_0=\gamma,\qquad c_j=-\gamma.
\]
Equating coefficients yields
\begin{equation}\label{eqsystem}
 X'-tu'=\gamma,\qquad 1-tX'+ru'=\gamma,\qquad Y'-t+rX'=-\gamma.
\end{equation}
Solving the first two equations and then the third yields
\[
 u'=\frac{1-(1+t)\gamma}{t^2+t-1},\qquad
 X'=\gamma+tu',\qquad Y'=t-rX'-\gamma.
\]
Here $t^2+t-1>0$ because $t=\tau>.91$. Hence the solution is unique. The coefficients $u,X,Y$ of \eqref{uXY} satisfy \eqref{eqsystem} by \eqref{sharp}, so $(u',X',Y')=(u,X,Y)$. In the shifted and rotated normalization, we have proved $P(z)=z^{-2j}P_*(z^j)$.

Undoing the rotation of the variable and the shift of the distinguished coefficient back to index $n$, we recover \eqref{allpairs} for some unimodular scalar $\lambda$. Since $u>0$, the lowest exponent of $P$ is $n-2j$, and hence $n\geq2j$. If the original coefficients are real, the coefficient $-t\lambda$ of $z^j$ in $Q$ forces $\lambda\in\{-1,1\}$. Conversely, every pair in \eqref{allpairs} satisfies \eqref{normal}; multiplication by a monomial, unimodular factors and the substitution $z\mapsto\lambda z^j$ preserve the largest coefficient modulus of the product. Equation \eqref{sharp} then gives equality.
\end{proof}

\section{Proof of Theorem~\ref{thm:concentration}}\label{sec:concentration}

We prove the lower bounds over $\C$ and give real examples for sharpness. We omit the superscript $\K$.

Let $\mathcal A(\mathbb T)$ be the Wiener algebra of continuous functions $H:\mathbb T\to\C$ with absolutely summable Fourier coefficients, equipped with the norm
\[
 \|H\|_A=\sum_{j\in\Z}|\widehat H(j)|,\qquad
 \widehat H(j)=\int_{\mathbb T}H(z)z^{-j}\,dm(z).
\]
We extend the coefficient notation $|H|_p$ to Fourier series whenever the corresponding sequence norm is finite (with the supremum for $p=\infty$). In particular $|H|_1=\|H\|_A$. For $1\le p\le\infty$, we use $\|a\|_p$ for the usual norm of a sequence $a\in\ell^p(\Z;\C)$. For sequences on $\Z$, convolution is $(a*b)_j=\sum_{i\in\Z}a_i b_{j-i}$ whenever the sum converges. Multiplication in the Wiener algebra corresponds to convolution, and $\|H_1H_2\|_A\le\|H_1\|_A\|H_2\|_A$. In estimates below, positive constants denoted by $c,C$ may change from line to line; subscripts indicate allowed parameter dependence.

\subsection{An exponential lower bound}
For the lower estimate we reflect the negative frequencies of the first factor.

\begin{lemma}\label{lem:exponential}
For $0<d,\eta\le1$ and every $k\ge0$,
\[
 \Lambda_k(d,\eta)\ge
 d\left(\frac{\sqrt{1-d^2/4}}{2}\,\eta
                 \left(\frac d2\right)^k\right)^{4/d+4}.
\]
\end{lemma}

\begin{proof}
Let $P(z)=\sum_{j\ge0}a_jz^j$ and $Q(z)=\sum_{j\ge0}b_jz^j$ be admissible in the definition of $\Lambda_k(d,\eta)$. By homogeneity take $|Q|_2=1$, and choose $n$ with $|a_n|=|P|_\infty$. Set $M_0=1/d$. The Laurent polynomial $S=z^{-n}P/a_n$ has constant coefficient $1$ and $\|S\|_A\le M_0$. Write $S=1+U+V$, where $U$ contains the strictly positive frequencies and $V$ the strictly negative ones. On $\mathbb T$ set
\[
 A=U+\overline V,\qquad J=\overline V-V .
\]
Then $A$ extends to an analytic polynomial with $A(0)=0$, $J$ is purely imaginary, and $S=1+A-J$. In particular, for $T>0$,
\[
 e^{TA}=e^{T(J-1)}+S K_T,\qquad
 K_T=\int_0^T e^{(T-s)A+s(J-1)}\,ds .
\]
Indeed, the derivative of the integrand with respect to $s$ is $-S e^{(T-s)A+s(J-1)}$; integration from $0$ to $T$ gives the identity. On $\mathbb T$ the modulus of $e^{T(J-1)}$ equals $e^{-T}$. Moreover, $\|A\|_A\le M_0-1$ and $\|J-1\|_A\le 2M_0$, so submultiplicativity of the algebra norm gives $\|K_T\|_A\le T e^{2M_0T}$. Multiplying by $Q$ and taking Fourier coefficients yields
\[
 |e^{TA}Q|_\infty \le e^{-T}+T e^{2M_0T}|SQ|_\infty .
\]
The first term uses $\|Q\|_{L^1(\mathbb T)}\le |Q|_2=1$; the second uses the convolution inequality for $\ell^1$ and $\ell^\infty$.

Set $\rho=1/(2M_0)$. On $|z|=\rho$ one has $|A(z)|\le\rho\|A\|_A\le1/2$. By the concentration of $Q$ and Parseval's identity,
\[
 \|Q(\rho\,\cdot)\|_{L^2(\mathbb T)}^2
 =\sum_{j\ge0}|b_j|^2\rho^{2j}\ge\eta^2\rho^{2k}.
\]
For a function $H(z)=\sum_{j\ge0}h_jz^j$ analytic on $\mathbb D$ with bounded Taylor coefficients, the same identity gives
$\sqrt{1-\rho^2}\,\|H(\rho\,\cdot)\|_{L^2(\mathbb T)}\le|H|_\infty$.
Apply this to $H=e^{TA}Q$. With $\alpha=\sqrt{1-\rho^2}\,\eta\rho^k$ we obtain
\[
 \alpha e^{-T/2}\le e^{-T}+T e^{2M_0T}|SQ|_\infty .
\]
Choose $T=2\log(2/\alpha)$, so that the left side equals $2e^{-T}$. Consequently
\[
 |SQ|_\infty\ge T^{-1} e^{-(2M_0+1)T}
                 \ge e^{-(2M_0+2)T}.
\]
Since $|PQ|_\infty=|a_n||SQ|_\infty$ and $|a_n|\ge d|P|_2$, substitution of $\rho=d/2$ proves the claim.
\end{proof}

\subsection{The critical lower bound}

The following observation will also be used in the proof of Theorem~\ref{thm:transition}.

\begin{lemma}\label{lem:convex-average}
If $U\in\mathcal A(\mathbb T)$, $\widehat U(0)=0$, $\|U\|_A\le1$, and $F:[-1,1]\to\R$ is continuous and convex, then
\[
 \int_{\mathbb T}F(\Re U)\,dm\le\int_{-\pi}^{\pi}F(\cos\theta)\,\frac{d\theta}{2\pi}.
\]
\end{lemma}
\begin{proof}
Write $\widehat U(j)=p_je^{i\phi_j}$ for $j\ne0$, with $p_j\ge0$ and $\sum_{j\ne0}p_j\le1$. Then $\Re U$ is a convex combination of the functions $\Re(e^{i\phi_j}z^j)$ and the constant zero. Each nonconstant term has the same distribution as $\cos\theta$ under Haar measure. Convexity gives the inequality, since $F(0)\le\int F(\cos\theta)\,d\theta/(2\pi)$.
\end{proof}

Let $\delta_0=(\mathbf1_{\{j=0\}})_{j\in\Z}$ denote the unit mass at zero. At $d=1/2$, shifting and normalizing the first factor gives a coefficient sequence of the form $\delta_0-\mu$, where $\mu_0=0$ and $\|\mu\|_1\le1$. A resolvent estimate for convolution by $\mu$ suffices.

\begin{lemma}\label{lem:critical}
Let $\mu\in\ell^1(\Z;\C)$ satisfy $\mu_0=0$ and $\|\mu\|_1\le1$. Then every nonzero $b\in\ell^2(\Z;\C)$ satisfies
\[
 \|b-\mu*b\|_\infty\ge
       \frac{1728}{3125}\frac{\|b\|_\infty^5}{\|b\|_2^4}.
\]
\end{lemma}
\begin{proof}
For $\lambda>0$, put
\[
 R_\lambda=\sum_{n=0}^\infty\frac{\mu^{*n}}{(1+\lambda)^{n+1}},\qquad \mu^{*0}=\delta_0.
\]
The series converges in $\ell^1(\Z;\C)$ and $\|R_\lambda\|_1\le1/\lambda$. Its Fourier series is $(1+\lambda-U)^{-1}$, where $U(z)=\sum_j\mu_jz^j$. By Parseval and Lemma~\ref{lem:convex-average}, applied to $F(x)=(1+\lambda-x)^{-2}$,
\[
 \|R_\lambda\|_2^2\le\int_{-\pi}^{\pi}\frac{d\theta}{2\pi(1+\lambda-\cos\theta)^2}
 =\frac{1+\lambda}{[\lambda(2+\lambda)]^{3/2}}.
\]
The integral follows by differentiating the identity $\int_{-\pi}^{\pi}(a-\cos\theta)^{-1}\,d\theta/(2\pi)=(a^2-1)^{-1/2}$ for $a>1$. The arithmetic--geometric mean inequality gives $(2+\lambda)^3\ge27(1+\lambda)^2/4$. Thus $\lambda\|R_\lambda\|_2\le(4\lambda/27)^{1/4}$.

Since $R_\lambda*((1+\lambda)\delta_0-\mu)=\delta_0$,
\[
 b=\lambda R_\lambda*b+R_\lambda*(b-\mu*b).
\]
Normalize $\|b\|_2=1$ and put $M_b=\|b\|_\infty$. By the convolution inequalities,
\[
 M_b\le(4\lambda/27)^{1/4}+\lambda^{-1}\|b-\mu*b\|_\infty.
\]
Taking $\lambda=(27/4)(4M_b/5)^4$ gives the asserted estimate. The general case follows by homogeneity.
\end{proof}

\subsection{Upper estimates}

The same family of examples gives the upper bounds in both Theorems~\ref{thm:concentration} and~\ref{thm:transition}.

\begin{lemma}\label{lem:upper-common}
There are absolute constants $\epsilon_0,c,C>0$ such that, for $k\ge0$ and $0<\eta\le1$,
\[
 \Lambda_k(d,\eta)\le
 \begin{cases}
 C(k+1)^{-5/2}e^{-ck\sqrt\epsilon},& d\le1/2,\quad 0\le\epsilon=d^{-1}-2\le\epsilon_0,\\
 C\big((k+1)^{-5/2}+(2d-1)(k+1)^{-1/2}\big),&1/2\le d\le1.
 \end{cases}
\]
\end{lemma}
\begin{proof}
Following the construction of Beauzamy and Enflo \cite[pp.~400--401]{BE}, put $g_a(\theta)=(\cos a-\cos\theta)_+$ on $[-\pi,\pi]$, where $x_+=\max(x,0)$, and extend periodically. The function $g_0=1-\cos\theta$ has constant Fourier coefficient one and Wiener norm two. For $0<a\le1$,
\[
 \|g_a-g_0\|_A\le Ca^2.
\]
Indeed, $g_a-g_0=\cos a-1+u_a$, where $u_a=(\cos\theta-\cos a)_+$ is supported on $[-a,a]$. We have $\|u_a\|_{L^2}=O(a^{5/2})$ and $\|u_a'\|_{L^2}=O(a^{3/2})$, where the derivative is taken in the weak sense. Cauchy--Schwarz and Parseval, applied separately to the Fourier coefficients with $|j|\le1/a$ and $|j|>1/a$, give $\|u_a\|_A=O(a^2)$.

For $d\le1/2$ take $a=c_0\sqrt\epsilon$ with $c_0>0$ sufficiently small, and set $g=g_a$. The preceding estimate gives $\widehat g(0)\ge d\|g\|_A$ and $\widehat g(0)\ge1/2$ for sufficiently small $\epsilon_0$. Also $g=0$ on $[-a,a]$ and $0\le g(\theta)\le\theta^2/2$. For $d\ge1/2$ take $a=0$ and $g(\theta)=1-((1-d)/d)\cos\theta$. Then $\widehat g(0)=1=d\|g\|_A$ and
\[
 0\le g(\theta)\le (2d-1)/d+\theta^2/2.
\]

For an integer $m\ge1$ put $D_m(z)=(1+z+\cdots+z^{m-1})/m$. On $-\pi\le\theta\le\pi$,
\[
 |D_m(e^{i\theta})|\le\min\{1,\pi/(m|\theta|)\}\quad(\theta\ne0).
\]
For $k\ge16$, take $L=\lfloor k/8\rfloor$ and $V=LD_L^4$. When $a>0$, put $m=\lceil2\pi/a\rceil$ and $W=D_m^{\lfloor k/(2m)\rfloor}$; when $a=0$, put $W=1$. The polynomial $Q=WV$ has degree at most $k$, nonnegative coefficients and $Q(1)=L$. Hence $|Q|_2\ge L/\sqrt{k+1}\ge c\sqrt{k}$. Also $|W|\le1$ on the circle, and for $a>0$ and $|\theta|\ge a$ we have $|W(e^{i\theta})|\le2e^{-cka}$, by the geometric sum estimate. Finally,
\[
 |V(e^{i\theta})|\le CL(1+L|\theta|)^{-4},\qquad
 \int_{\mathbb T}|V|\,dm\le C,\qquad
 \int_{-\pi}^{\pi}\theta^2|V(e^{i\theta})|\,\frac{d\theta}{2\pi}\le Ck^{-2}.
\]
It follows that the Fourier coefficient supremum $|gQ|_\infty\le\int|gQ|\,dm$ is at most $Ck^{-2}e^{-cka}$ if $d\le1/2$ and $C(k^{-2}+2d-1)$ if $d\ge1/2$.

The symmetric Fourier partial sums of $g$ have constant coefficient $\widehat g(0)$, Wiener norm at most $\|g\|_A$, and converge to $g$ in that norm. Shifting them to ordinary polynomials gives admissible first factors with coefficient $\ell^2$ norm at least $\widehat g(0)\ge1/2$. All coefficients are real, since $g$ is real and even. Taking the limit of the product coefficient bounds for fixed $k$ proves the estimates. For $k<16$, take $P=Q=1$ and enlarge $C$.
\end{proof}

\begin{proof}[Proof of Theorem~\ref{thm:concentration}]
For $d<1/2$ the lower bound is Lemma~\ref{lem:exponential}. For the reverse bound choose $d'\in[d,1/2)$ sufficiently close to $1/2$ to apply Lemma~\ref{lem:upper-common}. Since $\Lambda_k(d,\eta)\le\Lambda_k(d',\eta)$, this gives the exponential upper estimate.

Let $P=\sum_{j\ge0}a_jz^j$ and $Q=\sum_{j\ge0}b_jz^j$ be admissible at $d=1/2$, and choose $n$ with $|a_n|=|P|_\infty$. The coefficients of $z^{-n}P/a_n$ are $\delta_0-\mu$ with $\mu_0=0$, $\|\mu\|_1\le1$. Extend $b$ by zero to negative indices. By $|P|_2^2\le |P|_\infty |P|_1\le2|a_n|^2$ and $\|b\|_\infty\ge\eta|Q|_2/\sqrt{k+1}$, Lemma~\ref{lem:critical} gives
\begin{equation}\label{eq:critical-bound}
 \Lambda_k(1/2,\eta)\ge\frac{1728\eta^5}{3125\sqrt2(k+1)^{5/2}}.
\end{equation}
For $d>1/2$ let $P=\sum_{i\ge0}a_iz^i$ and $Q=\sum_{i\ge0}b_iz^i$ be admissible at $d$. Choose $n,j$ with $|a_n|=|P|_\infty$ and $|b_j|=|Q|_\infty$. In the coefficient of degree $n+j$ the contribution of $a_nb_j$ gives
\begin{equation}\label{eq:above-bound}
 |PQ|_\infty\ge(2|a_n|-|P|_1)|Q|_\infty
    \ge (2d-1)\frac{\eta}{\sqrt{k+1}}\,|P|_2|Q|_2.
\end{equation}
The upper bounds at and above half concentration follow from Lemma~\ref{lem:upper-common}.
\end{proof}

\section{Proof of Theorem~\ref{thm:transition}}\label{sec:window}

\begin{proof}[Proof of Theorem~\ref{thm:transition}]
First suppose $d\le1/2$ and put $\epsilon=d^{-1}-2$. Let $P=\sum_{j\ge0}a_jz^j$ and $Q=\sum_{j\ge0}b_jz^j$ be admissible, with $|Q|_2=1$. Choose $n$ so that $|a_n|=|P|_\infty$, and write $S=z^{-n}P/a_n=1-\mu$. Then $\widehat\mu(0)=0$ and $\|\mu\|_A\le R=1+\epsilon$. Put
\[
 A=(\mu_++\overline{\mu_-})/R,
\]
where $\mu_+$ and $\mu_-$ are the strictly positive and strictly negative frequency parts of $\mu$. Thus $A$ is analytic, $A(0)=0$, $\|A\|_A\le1$, and $\Re\mu=R\Re A$ on $\mathbb T$.

Set $h=\max\{(k+1)^{-1},\sqrt\epsilon\}$ and suppose first that $h\le1/128$. As in the critical case, use the resolvent of convolution by $\mu$, now in the form
\[
 \lambda=2h^2,\qquad U=\frac{\lambda}{1+\lambda-\mu}.
\]
The geometric series in the Wiener algebra gives $\|U\|_A\le\lambda/(\lambda-\epsilon)\le2$. Also, writing $a=1+\lambda$, Lemma~\ref{lem:convex-average} gives
\[
 \|U\|_{L^2}^2\le\lambda^2\int_{-\pi}^{\pi}
 \frac{d\theta}{2\pi(a-R\cos\theta)^2}
 =\frac{\lambda^2 a}{(a^2-R^2)^{3/2}}\le Ch,
\]
since $a-R\ge h^2$ and $a+R\ge2$.

We damp the resolvent where its denominator is small. Put $t=1-16h$ and
\[
 F(w)=\frac{t(1-w)}{1-tw},\qquad G=F(A).
\]
The expansion $F(w)=t-t(1-t)\sum_{j\ge1}t^{j-1}w^j$ gives $\|G\|_A\le2$. For $|w|\le1$, we have $|F(w)|\le1$, since $|1-tw|^2-t^2|1-w|^2\ge(1-t)^2$. If $1-\Re A\le8h^2$, then $|1-A|\le4h$ and $|G|\le1/4$, whereas $|U|\le2$. On the complementary set,
\[
 |U|\le\frac{\lambda}{\lambda-\epsilon+R(1-\Re A)}\le\frac29.
\]
Consequently,
\[
 \|GU\|_{L^\infty}\le\tfrac12,\qquad \|GU\|_{L^2}\le C\sqrt h.
\]

For every integer $J\ge1$, since $1-U=SU/\lambda$, we have the identity
\[
 G^JQ=(GU)^JQ+\lambda^{-1}G^J\sum_{j=1}^J U^j SQ.
\]
Cauchy--Schwarz bounds each Fourier coefficient of the first term by $C\sqrt h\,2^{-J}$. Using the Wiener norms of $G$ and $U$ in the second term gives
\begin{equation}\label{eq:resolvent-transition}
 |G^JQ|_\infty\le C\sqrt h\,2^{-J}+C h^{-2}4^J|SQ|_\infty.
\end{equation}

Put $\rho=1-64h\ge1/2$. By Schwarz's lemma, $|A(z)|\le\rho$ for $|z|=\rho$. On $|w|\le\rho$,
\[
 |F(w)|\ge\frac{t}{1+(1-t)|w|/|1-w|}\ge\frac{7/8}{1+1/4}>\frac23.
\]
The function $G^JQ$ is analytic, so Parseval's identity on the circle of radius $\rho$ and the concentration of $Q$ give
\[
 |G^JQ|_\infty\ge\sqrt{1-\rho^2}\,\eta\rho^k(2/3)^J
 \ge\sqrt h\,\eta e^{-128kh}(2/3)^J.
\]
Choose $J=\lceil C_0(1+\log(1/\eta)+kh)\rceil$ with a sufficiently large absolute $C_0$. Since $2^{-J}/(2/3)^J=(3/4)^J$, the first term on the right of \eqref{eq:resolvent-transition} is at most half the last lower bound. It follows that
\[
 |SQ|_\infty\ge c\eta h^{5/2}e^{-128kh}6^{-J}\ge c_\eta h^{5/2}e^{-Ckh}.
\]
Now $h\ge(k+1)^{-1}$, $kh\le1+k\sqrt\epsilon$, and $|a_n|\ge d|P|_2$. This proves the lower bound for $d\le1/2$. Choose $\epsilon_0$ no larger than in Lemma~\ref{lem:upper-common}, with $\sqrt{\epsilon_0}\le1/128$. For the finitely many $k$ for which $h>1/128$, Lemma~\ref{lem:exponential}, applied at the smallest permitted $d$, gives a uniform lower bound.

For $d\ge1/2$, admissibility at $d$ implies admissibility at $1/2$. The estimates \eqref{eq:critical-bound} and \eqref{eq:above-bound} give
\[
 \Lambda_k(d,\eta)\ge\max\left\{\frac{1728\eta^5}{3125\sqrt2(k+1)^{5/2}},\frac{(2d-1)\eta}{\sqrt{k+1}}\right\}.
\]
The upper bounds are those of Lemma~\ref{lem:upper-common}.
\end{proof}

\section{Proof of Theorem~\ref{thm:jensen}}\label{sec:jensen-new}

\begin{proof}[Proof of Theorem~\ref{thm:jensen}]
Fix $0<p\le\infty$ and $0<d<1$. For the lower bound, take an admissible polynomial $P$ in the definition of $C_p(d,k)$, normalized by $|P|_p=1$. Each coefficient has modulus at most one. Fix $0<x<R<1$ and put $L=-\log(1-R)$ and $w=(R-x)/(R+x)$. On $|z|=R$ one has $\log|P|\le L$. The function $\log|P|-L$ is nonpositive on $|z|=R$. The Poisson kernel for this disk, evaluated at a point of modulus $x$, is bounded below by $w$. The Poisson majorant and the radial monotonicity of the logarithmic mean therefore give
\[
 \log\max_{|z|=x}|P(z)|\le (1-w)L+w\log M(P).
\]
By Cauchy's estimate,
\[
 d\le (k+1)^{1/p}x^{-k}\exp((1-w)L)M(P)^w,
\]
where $1/\infty=0$. For $k\ge1$ this implies
\[
 \frac{C_p(d,k)}k\ge\frac{1}{w}\left(\frac{\log d-p^{-1}\log(k+1)-(1-w)L}{k}+\log x\right).
\]
Taking the lower limit for fixed $x,R$ and then letting $R\uparrow1$, we obtain
\[
 \liminf_{k\to\infty}\frac{C_p(d,k)}k\ge\frac{1+x}{1-x}\log x.
\]
Letting $x\uparrow1$ gives the lower bound $-2$.

Beauzamy used a singular inner function associated with a point mass to prove sharpness of his radial estimate \cite[pp.~202--203]{BJ95}. Fix $0<r<1$ and take its dilate
\[
 f(z)=\exp\!\left(-\frac{1-rz}{1+rz}\right),\qquad
 h(y)=\log\max_{|z|=y}|f(z)|=\log f(y)=-\frac{1-ry}{1+ry}
 \quad(0<y<1/r).
\]
Put $v=h'(1)=2r/(1+r)^2$. Given $\varepsilon>0$, choose $1<R_0<1/r$ so close to one that
\[
 h(R_0)-h(1)<(v+\varepsilon/2)\log R_0.
\]
Write $f^N=\sum_{j\ge0}a_{N,j}z^j$. By Cauchy's estimate, for every $u>0$,
\[
 \sum_{j>Nu}|a_{N,j}|\le
 \frac{\exp(N(h(R_0)-u\log R_0))}{1-R_0^{-1}}.
\]
In particular, the tail beyond $N(v+\varepsilon)$ is $O(e^{Nh(1)-cN})$ for some $c>0$. Choose $B>v+\varepsilon$ so large that $h(R_0)-B\log R_0<\min_{|z|\le1}\log|f(z)|$. The Taylor section $P_N=\sum_{j=0}^{\lceil BN\rceil}a_{N,j}z^j$ has real coefficients and, by Rouch\'e's theorem, no zeros in the closed disk for sufficiently large $N$. Thus $M(P_N)=P_N(0)=e^{-N}$. The same tail estimate shows $P_N(1)=e^{Nh(1)}(1+o(1))$.

On vectors of length at most $\lceil BN\rceil+1$, the $\ell^1$ and $\ell^p$ quasi-norms differ by at most the factor $(\lceil BN\rceil+1)^{|1-1/p|}$ in either direction. Evaluation at one therefore gives
\[
 |P_N|_p\ge (\lceil BN\rceil+1)^{-|1-1/p|}|P_N(1)|.
\]
The tail beyond $N(v+\varepsilon)$ has exponentially small relative $\ell^p$ quasi-norm, by the same comparison and the Cauchy estimate. Now take $N=\lfloor k/(v+\varepsilon)\rfloor$. For $p<\infty$ we have $\delta_{k,p}(P_N)\to1$, and for $p=\infty$ the largest coefficient lies among the first $k+1$ for sufficiently large $k$. Since $d<1$, these polynomials are admissible, and
\[
 \limsup_{k\to\infty}\frac{C_p(d,k)}k\le-\frac{1+h(1)}{v+\varepsilon}.
\]
As $\varepsilon\downarrow0$ the right side tends to $-(1+r)$, and letting $r\uparrow1$ completes the proof.
\end{proof}

\subsection{Comparison with Hurwitz polynomials}
\begin{corollary}\label{cor:hurwitz}
At concentration $\delta_k(P)\ge1/2$, the ratio of the infimum of $K(P)=M(P)/|P|_1$ over nonzero Hurwitz polynomials to the infimum over all nonzero complex polynomials is $\exp((2-2\log2)k+o(k))$. The same asymptotic holds when the unrestricted concentration is required to equal $1/2$.
\end{corollary}
\begin{proof}
For real polynomials having all their zeros in the open left half-plane, the theorem of Rigler, Trimble and Varga \cite{RTV} gives at $d=1/2$ the extremizer $B_k(z)=(1+z)^{2k+1}$. Indeed its normalized coefficient distribution is binomial and $\delta_k(B_k)=1/2$. Hence
\[
 \frac{M(B_k)}{|B_k|_1}=2^{-(2k+1)},\qquad
 \frac{M(B_k)/|B_k|_1}{\inf_{\delta_k(P)\ge1/2} M(P)/|P|_1}
   =\exp\!\big((2-2\log2)k+o(k)\big).
\]
To impose exact concentration, take a nonzero polynomial $P$ with $\delta=\delta_k(P)\ge1/2$, put $c=2\delta-1$ and choose $L>k+\deg P$. The two copies of the coefficient sequence in $Q=P(1+cz^L)$ have disjoint supports, whence $\delta_k(Q)=1/2$ and $|Q|_1=(1+c)|P|_1$. Jensen's formula gives $M(Q)=M(P)$, since $0\le c\le1$. Thus $K(Q)\le K(P)$, which proves the equality of the two infima. Theorem~\ref{thm:jensen} gives the same logarithmic rate for the infimum over real polynomials; the construction just given preserves real coefficients. Hence there are real polynomials $Q_k$ with $\delta_k(Q_k)=1/2$ and
\[
 \log\frac{K(B_k)}{K(Q_k)}=(2-2\log 2)k+o(k).
\]
In particular the ratio in \cite[Section~6]{VP} exceeds $2$ for all sufficiently large $k$, even for the binomial comparison polynomial $B_k$.
\end{proof}

\section*{Acknowledgements}
The authors thank Emanuel Carneiro and Carlos Gustavo Moreira for helpful discussions.

G. A. acknowledges support from FAPESQ (Grant 2457/2026). D. M. P. acknowledges support from CNPq (Grants 406457/2023-9, 403964/2024-5 and 305807/2025-0). E. V. T. acknowledges support from the Grayce B. Kerr Chair at Oklahoma State University and the DARPA Exponentiating Mathematics (ExpMath) program (Agreement HR0011262E029).

\section*{Declarations}
\textbf{Data availability.} No datasets were generated or analysed in this study.

\textbf{Competing interests.} The authors declare no competing interests.

\textbf{Use of artificial intelligence.} The authors used ChatGPT and AI tools from E. V. Teixeira's DARPA Exponentiating Mathematics (ExpMath) project in the preparation of this paper, initially to combine their approaches to Theorem~\ref{main} and explore further proof strategies. AI also suggested the concentration classification, contributed to proofs and sharpness examples, and assisted with symbolic computations and exposition. In subsequent revisions, the authors directed the search for more elementary and conceptually transparent proofs, notably through duality and resolvent methods. The authors take responsibility for the final manuscript.

\end{document}